\documentclass[11pt]{article}

\usepackage[margin=1in]{geometry}
\usepackage{amsmath,amssymb,amsthm,mathtools}
\usepackage{booktabs,longtable,array}
\usepackage{microtype}
\usepackage[T1]{fontenc}
\usepackage{lmodern}
\usepackage{hyperref}
\usepackage{xcolor}

\hypersetup{
  colorlinks=true,
  linkcolor=blue!50!black,
  citecolor=blue!50!black,
  urlcolor=blue!50!black,
  pdftitle={Obstructions to Ribbon-Schur Positivity for Clique-Chain LLT Polynomials},
  pdfauthor={Michael Kim},
  pdfsubject={Ribbon-Schur positivity and unicellular LLT polynomials},
  pdfkeywords={LLT polynomials, ribbon Schur functions, unit interval graphs, Schur positivity}
}

\newtheorem{theorem}{Theorem}[section]
\newtheorem{proposition}[theorem]{Proposition}
\newtheorem{lemma}[theorem]{Lemma}

\theoremstyle{remark}
\newtheorem{remark}[theorem]{Remark}

\newcommand{\LLT}{\operatorname{LLT}}
\newcommand{\asc}{\operatorname{asc}}
\newcommand{\Des}{\operatorname{Des}}
\newcommand{\SYT}{\operatorname{SYT}}
\newcommand{\Sym}{\mathrm{Sym}}
\newcommand{\NN}{\mathbb{N}}
\newcommand{\ZZ}{\mathbb{Z}}
\newcommand{\RR}{\mathbb{R}}
\newcommand{\A}{\mathcal A}
\newcommand{\B}{\mathcal B}
\newcommand{\veeone}{\mathbin{\vee}}

\title{Obstructions to Ribbon--Schur Positivity for Clique-Chain LLT Polynomials}
\author{Michael Kim\\\small Rutgers University}
\date{December 2026}

\begin{document}
\maketitle

\begin{abstract}
Unicellular LLT polynomials of unit interval graphs are Schur-positive, but a nonnegative expansion in ribbon Schur functions is a stronger property known for only special graph families. We prove a uniform necessary inequality for the ribbon-positive cone,
\[
[s_{(n-2,2)}]f \leq [s_{(n-1,1)}]f + [s_{(n-2,1,1)}]f,
\]
and use it to exhibit a five-vertex clique-chain whose $q^2$-coefficient is not ribbon-positive. We also prove an infinite-family result: for every $r\geq 3$, the $q^2$-coefficient of the LLT polynomial associated with the chain $T_r$ of $r$ triangles is not ribbon-positive. A bounded exact search over all 59 clique chains with at least three maximal cliques and between four and eight vertices identifies 17 graph--degree pairs whose corresponding coefficients violate the inequality. We give two additional counterexamples certified by explicit integral separating functionals. All finite computations are reproduced by standalone Python programs using exact integer arithmetic.
\end{abstract}

\section{Introduction}

Unicellular LLT polynomials admit a coloring model on naturally labeled unit interval graphs. If $G$ is such a graph, then
\[
 \LLT_G(X;q)=\sum_{\kappa:V(G)\to\NN}q^{\asc_G(\kappa)}\prod_{v\in V(G)}x_{\kappa(v)},
 \qquad
 \asc_G(\kappa)=\#\{(i,j)\in E(G):i<j,\ \kappa(i)<\kappa(j)\}.
\]
They are symmetric and Schur-positive. The graph-coloring model and its relation to chromatic quasisymmetric functions are developed in, for example, Alexandersson--Panova~\cite{AlexanderssonPanova2018}. The general Schur-positivity theorem is representation-theoretic, and a number of combinatorial approaches to Schur expansions are known. Relevant work includes the dual-equivalence approach of Roberts~\cite{Roberts2014}, the melting-lollipop formulas of Huh--Nam--Yoo~\cite{HuhNamYoo2020}, and Wang's ribbon--Schur expansions for two-headed melting lollipops~\cite{Wang2025}. Very recently, Jiang, Jing, and Liu~\cite{JiangJingLiu2026} gave positive tableau formulas for Schur coefficients of LLT polynomials indexed by arbitrary tuples of vertical strips, a framework that includes the one-cell-component (unicellular) case. The present paper addresses a different, stronger question: whether these LLT polynomials admit nonnegative expansions in the ribbon-Schur basis. The original Schur-positivity theorem is due to Grojnowski and Haiman~\cite{GrojnowskiHaiman2007}.

A natural strengthening is to ask whether
\begin{equation}\label{eq:ribbon-positive}
 \LLT_G(X;q)=\sum_{\alpha\vDash n}b_\alpha(q)r_\alpha(X),
 \qquad b_\alpha(q)\in\ZZ_{\geq0}[q],
\end{equation}
where $n=|V(G)|$ and $r_\alpha$ denotes the ribbon Schur function indexed by the composition $\alpha$. Wang~\cite{Wang2025} proves such expansions for a substantial family of two-headed melting-lollipop graphs. The question is whether this positivity might extend to broader clique-chain families.

We write $K_{c_1}\veeone\cdots\veeone K_{c_r}$ for a chain of cliques in which consecutive cliques share exactly one vertex and nonconsecutive cliques are disjoint. The results below include the following individual examples, in addition to the infinite triangle-chain family introduced in Section~\ref{sec:triangle-family}:
\begin{center}
\small
\begin{tabular}{@{}lll@{}}
\toprule
Graph & Area sequence & Coefficient used\\
\midrule
$K_2\veeone K_3\veeone K_2$ & $(1,2,1,1)$ & $[q^2]$\\
$K_2\veeone K_4\veeone K_2$ & $(1,3,2,1,1)$ & $[q^4]$\\
$K_2\veeone K_5\veeone K_2$ & $(1,4,3,2,1,1)$ & $[q^4]$\\
$K_2\veeone K_3\veeone K_4\veeone K_2$ & $(1,2,1,3,2,1,1)$ & $[q^2]$\\
$K_3\veeone K_4\veeone K_3$ & $(2,1,3,2,1,2,1)$ & $[q^3]$\\
\bottomrule
\end{tabular}
\end{center}

The five-vertex example and the triangle-chain family are detected by the three-shape inequality proved below. Two further examples are also detected by that inequality, while the six- and eight-vertex examples $K_2\veeone K_4\veeone K_2$ and $K_3\veeone K_4\veeone K_3$ require tailored separating functionals. A bounded search, described in Section~\ref{sec:finite-search}, finds further instances in small orders.

To the best of our knowledge, the five-vertex obstruction exhibited here and the infinite family of triangle-chain counterexamples have not previously been identified as failures of ribbon-Schur positivity for clique-chain unicellular LLT polynomials. In particular, the infinite-family result establishes a systematic obstruction rather than a finite collection of computational counterexamples. The three-shape inequality in Proposition~\ref{prop:hook-inequality} may also constitute a new necessary condition for membership in the ribbon-positive cone. The additional finite examples and bounded computational search provide further evidence of the limitations of ribbon-Schur positivity in this graph family. We regard these results as potentially novel contributions, while making no claim that the finite examples are minimal outside the stated search range or that the inequality characterizes the ribbon-positive cone.

\begin{remark}[Scope]
The results concern ribbon--Schur positivity, not Schur positivity. In particular, none of the examples contradicts the Grojnowski--Haiman theorem. They also do not solve the problem of finding a combinatorial formula for the Schur coefficients of arbitrary unit-interval-graph LLT polynomials. The results establish exact counterexamples to a possible strengthening that one might otherwise try to use as an intermediate step, and an infinite family on which that strengthening fails.
\end{remark}

\section{Ribbon expansions and a necessary Schur-coefficient inequality}

For a composition $\alpha=(\alpha_1,\ldots,\alpha_\ell)\vDash n$, define
\[
 S(\alpha)=\{\alpha_1,\alpha_1+\alpha_2,\ldots,
 \alpha_1+\cdots+\alpha_{\ell-1}\}\subseteq[n-1].
\]
For a standard Young tableau $T$, use the descent convention
\[
 \Des(T)=\{i\in[n-1]: i+1\text{ lies in a strictly lower row than }i\}.
\]
The standard ribbon expansion is
\begin{equation}\label{eq:ribbon-exp}
 r_\alpha=\sum_{\lambda\vdash n}d_{\lambda,S(\alpha)}s_\lambda,
 \qquad
 d_{\lambda,S}=\#\{T\in\SYT(\lambda):\Des(T)=S\}.
\end{equation}
See, for example,~\cite[Proposition~2.7]{Wang2025}.

Call a homogeneous symmetric function $f\in\Sym_n$ \emph{ribbon-positive} if it belongs to the cone
\[
 \mathcal C_n^{\mathrm{rib}}=
 \left\{\sum_{\alpha\vDash n}c_\alpha r_\alpha:c_\alpha\in\RR_{\geq0}\right\}.
\]
This real-cone definition is convenient: any expansion as in~\eqref{eq:ribbon-positive} forces every coefficient $[q^j]\LLT_G$ to belong to this cone. The cone $\mathcal C_n^{\mathrm{rib}}$ is generated specifically by ribbon Schur functions. It should be distinguished from the cone of symmetric functions with nonnegative fundamental-quasisymmetric expansion considered by Billera, Thomas, and van Willigenburg~\cite{BilleraThomasVanWilligenburg2006}; the two positivity questions use different generating families.

\begin{proposition}[A three-shape inequality]\label{prop:hook-inequality}
Let $n\geq4$ and let
\[
 f=\sum_{\lambda\vdash n}a_\lambda s_\lambda\in\mathcal C_n^{\mathrm{rib}}.
\]
Then
\begin{equation}\label{eq:hook-inequality}
 a_{(n-2,2)}\leq a_{(n-1,1)}+a_{(n-2,1,1)}.
\end{equation}
\end{proposition}

\begin{proof}
It is enough, by~\eqref{eq:ribbon-exp}, to prove the inequality coefficientwise for each ribbon. Fix $S\subseteq[n-1]$. A standard tableau of shape $(n-1,1)$ has exactly one descent, and for each singleton $S$ there is exactly one such tableau with descent set $S$. A standard tableau of shape $(n-2,1,1)$ has exactly two descents. If $b_1<b_2$ are the entries in its second and third rows, respectively, its descent set is exactly $\{b_1-1,b_2-1\}$. Conversely, every two-element subset of $[n-1]$ determines a unique such tableau: put the corresponding two entries in the lower rows and fill the first row with the remaining entries in increasing order.

Now consider a standard tableau of shape $(n-2,2)$. Let $b_1<b_2$ be the entries in its second row. Its descent set is either the singleton $\{b_1-1\}$ (when $b_2=b_1+1$) or the two-element set $\{b_1-1,b_2-1\}$ (when $b_2>b_1+1$). In either case the descent set determines $b_1,b_2$, so there is at most one tableau of shape $(n-2,2)$ with any prescribed descent set. Consequently, for every $S\subseteq[n-1]$,
\[
 d_{(n-2,2),S}\leq d_{(n-1,1),S}+d_{(n-2,1,1),S}.
\]
Multiplying by the nonnegative ribbon coefficients and summing proves~\eqref{eq:hook-inequality}.
\end{proof}

\begin{remark}
Inequality~\eqref{eq:hook-inequality} is necessary, not sufficient, for ribbon positivity. It is useful because it is uniform in $n$ and requires only three Schur coefficients. A violation gives an immediate separating functional, namely
\[
 f\longmapsto a_{(n-1,1)}+a_{(n-2,1,1)}-a_{(n-2,2)},
\]
which is nonnegative on every ribbon Schur function.
\end{remark}

\section{A five-vertex obstruction and an infinite triangle-chain family}

\subsection[The five-vertex chain K2-K3-K2]{The five-vertex chain $K_2\veeone K_3\veeone K_2$}

Let $G_5=K_2\veeone K_3\veeone K_2$ have maximal cliques
\[
 \{1,2\},\qquad \{2,3,4\},\qquad \{4,5\}.
\]
Its area sequence is $(1,2,1,1)$. Exact coloring enumeration and the Kostka transition give
\begin{equation}\label{eq:G5-expansion}
 [q^2]\LLT_{G_5}(X;q)
 =s_{(4,1)}+5s_{(3,2)}+3s_{(3,1,1)}.
\end{equation}
For $n=5$, Proposition~\ref{prop:hook-inequality} requires
\[
 a_{(3,2)}\leq a_{(4,1)}+a_{(3,1,1)}.
\]
The coefficient in~\eqref{eq:G5-expansion} has $5>1+3$, so it is not ribbon-positive. Consequently, $\LLT_{G_5}$ has no expansion of the form~\eqref{eq:ribbon-positive}. This is the smallest example detected by the three-shape inequality in the bounded search of Section~\ref{sec:finite-search}; we do not claim that it is the smallest ribbon-negative clique chain.

\subsection{An infinite family of triangle-chain obstructions}
\label{sec:triangle-family}

For $r\geq1$, let
\[
 T_r=\underbrace{K_3\veeone K_3\veeone\cdots\veeone K_3}_{r\text{ cliques}},
\]
where consecutive triangles share one vertex and nonconsecutive triangles are disjoint. Equivalently, $T_r$ has vertex set $[2r+1]$ and maximal cliques
\[
 C_i=\{2i-1,2i,2i+1\},\qquad 1\leq i\leq r.
\]
Its area sequence is $(2,1,2,1,\ldots,2,1)$.

\begin{theorem}\label{thm:triangle-chain-family}
For every $r\geq3$, the unicellular LLT polynomial of $T_r$ is not ribbon-Schur-positive. More precisely, putting $n=2r+1$ and writing
\[
 [q^2]\LLT_{T_r}(X;q)=\sum_{\lambda\vdash n}a_\lambda s_\lambda,
\]
one has
\begin{align*}
 a_{(n-1,1)}&=r,\\
 a_{(n-2,2)}&=\binom r2+2r-2,\\
 a_{(n-2,1,1)}&=\binom r2.
\end{align*}
In particular,
\[
 a_{(n-2,2)}-a_{(n-1,1)}-a_{(n-2,1,1)}=r-2>0,
\]
which violates Proposition~\ref{prop:hook-inequality}.
\end{theorem}

\begin{proof}
For a vertex $j$, let
\[
 \delta_j=\#\{i<j:(i,j)\in E(T_r)\}.
\]
From the clique description,
\[
 \delta_1=0,\qquad \delta_{2i}=1\ (1\leq i\leq r),\qquad
 \delta_{2i+1}=2\ (1\leq i\leq r).
\]
For a partition $\mu\vdash n$, write
\[
 c_\mu=[m_\mu]\,[q^2]\LLT_{T_r}(X;q).
\]
We first count three monomial coefficients.

For content $(n-1,1)$, a coloring is determined by the vertex $j$ assigned color $2$, with all other vertices assigned color $1$. Its ascent number is $\delta_j$. There are exactly $r$ vertices with $\delta_j=2$, hence
\[
 c_{(n-1,1)}=r.
\]

For content $(n-2,2)$, choose two vertices $u<v$ to receive color $2$. The ascent number is
\[
 \delta_u+\delta_v-\mathbf 1_{\{u,v\}\in E(T_r)}.
\]
The nonedge pairs with $\delta_u+\delta_v=2$ are the $r-1$ pairs consisting of vertex $1$ and one of $5,7,\ldots,2r+1$, together with the $\binom r2$ pairs of even vertices. There are $2r-1$ edges whose endpoint $\delta$-values are $1$ and $2$; choosing both endpoints of any such edge gives ascent number $2$. These are all possibilities, so
\[
 c_{(n-2,2)}=(r-1)+\binom r2+(2r-1)
 =\binom r2+3r-2.
\]

For content $(n-2,1,1)$, choose an unordered pair $u<v$ for the two singleton colors and assign colors $2,3$ to them in either order. For a nonedge pair, both assignments have ascent number $\delta_u+\delta_v$. Thus the nonedge pairs counted above contribute
\[
 2\left(r-1+\binom r2\right).
\]
Among adjacent pairs, the edge $(1,3)$ contributes ascent number $2$ for exactly one of its two color assignments. Each of the $2r-1$ edges with endpoint $\delta$-values $1$ and $2$ also contributes ascent number $2$ for exactly one assignment. No other adjacent pair contributes exactly two ascents. Therefore
\[
 c_{(n-2,1,1)}
 =2\left(r-1+\binom r2\right)+1+(2r-1)
 =r^2+3r-2.
\]

It remains to convert these monomial coefficients to Schur coefficients. The relevant Kostka numbers are
\[
 K_{(n-1,1),(n-2,2)}=1,\qquad
 K_{(n-1,1),(n-2,1,1)}=2,\qquad
 K_{(n-2,2),(n-2,1,1)}=1.
\]
Also $a_{(n)}=0$, since the all-equal coloring has ascent number zero. Triangularity of the Kostka transition gives
\begin{align*}
 a_{(n-1,1)}&=c_{(n-1,1)}=r,\\
 a_{(n-2,2)}&=c_{(n-2,2)}-a_{(n-1,1)}
 =\binom r2+2r-2,\\
 a_{(n-2,1,1)}&=c_{(n-2,1,1)}-2a_{(n-1,1)}-a_{(n-2,2)}
 =\binom r2.
\end{align*}
The difference in the theorem is therefore $r-2$, which is positive for $r\geq3$.
\end{proof}

\begin{remark}
For $r=2$, the area sequence of $T_2=K_3\veeone K_3$ is $(2,1,2,1)$, which is Wang's two-headed melting-lollipop Example~4.5~\cite{Wang2025}. The inequality above has margin zero for $r=2$, whereas every $r\geq3$ gives a strict violation. This is consistent with Wang's ribbon-positive formula for the two-triangle case.
\end{remark}

\section{A six-vertex obstruction}

Let $G_6=K_2\veeone K_4\veeone K_2$ have maximal cliques
\[
 \{1,2\},\qquad \{2,3,4,5\},\qquad \{5,6\}.
\]
Its area sequence is $(1,3,2,1,1)$. Direct enumeration of colorings gives
\begin{align}\label{eq:G6-expansion}
 [q^4]\LLT_{G_6}(X;q)={}&s_{(4,2)}+3s_{(4,1,1)}+s_{(3,3)}
 +8s_{(3,2,1)}\notag\\
 &+3s_{(3,1,1,1)}+s_{(2,2,2)}+s_{(2,2,1,1)}.
\end{align}

Define an integral linear functional $\Psi:\Sym_6\to\ZZ$ by
\[
 \Psi(s_\lambda)=
 \begin{cases}
 1,&\lambda\in\B:=\{(4,1,1),(3,3),(3,1,1,1)\},\\
 -1,&\lambda=(3,2,1),\\
 0,&\text{otherwise}.
 \end{cases}
\]
For $S\subseteq[5]$, put
\[
 B_S=\sum_{\lambda\in\B}d_{\lambda,S}.
\]
By~\eqref{eq:ribbon-exp},
\begin{equation}\label{eq:Psi-ribbon}
 \Psi(r_\alpha)=B_{S(\alpha)}-d_{(3,2,1),S(\alpha)}.
\end{equation}

\begin{lemma}\label{lem:Psi-nonnegative}
For every composition $\alpha\vDash6$, one has $\Psi(r_\alpha)\geq0$.
\end{lemma}

\begin{proof}
If $d_{(3,2,1),S(\alpha)}=0$, the claim is immediate. The descent-set distribution of shape $(3,2,1)$ has support on exactly the 14 sets listed in Table~\ref{tab:psi-certificate}. The table gives $B_S-d_{(3,2,1),S}\geq0$ in every case. The hook-length formula gives $|\SYT(3,2,1)|=16$, and the entries in the second column sum to 16, so the list is exhaustive.
\end{proof}

\small
\begin{longtable}{@{}c r r r@{}}
\caption{All descent sets with $d_{(3,2,1),S}>0$.}\label{tab:psi-certificate}\\
\toprule
$S$ & $d_{(3,2,1),S}$ & $B_S$ & $\Psi(r_{\alpha(S)})$\\
\midrule
\endfirsthead
\toprule
$S$ & $d_{(3,2,1),S}$ & $B_S$ & $\Psi(r_{\alpha(S)})$\\
\midrule
\endhead
$\{1,3\}$ & 1 & 1 & 0\\
$\{1,4\}$ & 1 & 2 & 1\\
$\{2,3\}$ & 1 & 1 & 0\\
$\{2,4\}$ & 2 & 2 & 0\\
$\{2,5\}$ & 1 & 2 & 1\\
$\{3,4\}$ & 1 & 1 & 0\\
$\{3,5\}$ & 1 & 1 & 0\\
$\{1,2,4\}$ & 1 & 1 & 0\\
$\{1,2,5\}$ & 1 & 1 & 0\\
$\{1,3,4\}$ & 1 & 1 & 0\\
$\{1,3,5\}$ & 2 & 2 & 0\\
$\{1,4,5\}$ & 1 & 1 & 0\\
$\{2,3,5\}$ & 1 & 1 & 0\\
$\{2,4,5\}$ & 1 & 1 & 0\\
\bottomrule
\end{longtable}
\normalsize

\begin{theorem}\label{thm:G6}
There are no polynomials $b_\alpha(q)\in\ZZ_{\geq0}[q]$ such that
\[
 \LLT_{G_6}(X;q)=\sum_{\alpha\vDash6}b_\alpha(q)r_\alpha(X).
\]
\end{theorem}

\begin{proof}
If such an expansion existed, then its $q^4$-coefficient would be a nonnegative linear combination of degree-six ribbons. Lemma~\ref{lem:Psi-nonnegative} would force its $\Psi$-value to be nonnegative. But~\eqref{eq:G6-expansion} gives
\[
 \Psi([q^4]\LLT_{G_6})=3+1+3-8=-1,
\]
a contradiction.
\end{proof}

\section{Two further obstructions from the three-shape inequality}

The general inequality in Proposition~\ref{prop:hook-inequality} detects two more small clique chains. The exact Schur expansions below are obtained by enumerating the colorings in the definition of $\LLT_G$ and performing the Kostka transition.

\subsection[The chain K2--K5--K2]{The chain $K_2\veeone K_5\veeone K_2$}
Let $G_7$ have maximal cliques
\[
 \{1,2\},\qquad\{2,3,4,5,6\},\qquad\{6,7\}.
\]
Its area sequence is $(1,4,3,2,1,1)$, and
\begin{align}\label{eq:G7-expansion}
 [q^4]\LLT_{G_7}(X;q)={}&s_{(6,1)}+5s_{(5,2)}+3s_{(5,1,1)}+4s_{(4,3)}\notag\\
 &+7s_{(4,2,1)}+3s_{(4,1,1,1)}+4s_{(3,3,1)}\notag\\
 &+s_{(3,2,2)}+s_{(3,2,1,1)}.
\end{align}
The three coefficients in~\eqref{eq:hook-inequality} are
\[
 a_{(6,1)}=1,\qquad a_{(5,2)}=5,\qquad a_{(5,1,1)}=3,
\]
so $5>1+3$. Hence $[q^4]\LLT_{G_7}$ is not ribbon-positive, and therefore $\LLT_{G_7}$ has no expansion of the form~\eqref{eq:ribbon-positive}.

\subsection[The chain K2--K3--K4--K2]{The chain $K_2\veeone K_3\veeone K_4\veeone K_2$}
Let $G_8'$ have maximal cliques
\[
 \{1,2\},\qquad\{2,3,4\},\qquad\{4,5,6,7\},\qquad\{7,8\}.
\]
Its area sequence is $(1,2,1,3,2,1,1)$, and
\begin{equation}\label{eq:G8prime-expansion}
 [q^2]\LLT_{G_8'}(X;q)=2s_{(7,1)}+9s_{(6,2)}+6s_{(6,1,1)}+s_{(5,3)}.
\end{equation}
Here
\[
 a_{(7,1)}=2,\qquad a_{(6,2)}=9,\qquad a_{(6,1,1)}=6,
\]
and $9>2+6$. Thus $[q^2]\LLT_{G_8'}$ is not ribbon-positive, so $\LLT_{G_8'}$ has no expansion of the form~\eqref{eq:ribbon-positive}.

\section{A bounded search among small clique chains}
\label{sec:finite-search}

The three-shape inequality supplies an inexpensive test for ribbon positivity. We implemented an exact search over every clique-size sequence $(c_1,\ldots,c_t)$ with $t\geq3$, $c_i\geq2$, and total number of vertices
\[
 n=1+\sum_{i=1}^t(c_i-1)\in\{4,5,6,7,8\},
\]
identifying a sequence with its reversal. This produces 59 clique chains. For each graph and every $q$-degree from zero through its number of edges, the program enumerates colorings of every partition content, converts the resulting monomial coefficients to the Schur basis by the Kostka matrix, and tests Proposition~\ref{prop:hook-inequality}.

The search finds 17 graph--degree pairs for which the inequality is violated. Table~\ref{tab:finite-search} records the relevant Schur coefficients. In the table, $(c_1,\ldots,c_t)$ denotes $K_{c_1}\veeone\cdots\veeone K_{c_t}$, and
\[
 \Delta=a_{(n-2,2)}-a_{(n-1,1)}-a_{(n-2,1,1)}.
\]
A positive value of $\Delta$ certifies that the indicated LLT coefficient is not ribbon-positive. The two rows marked by $*$ are the examples already treated in Section~5.

\begin{table}[ht]
\centering
\small
\setlength{\tabcolsep}{4pt}
\begin{tabular}{@{}r l r r r r r@{}}
\toprule
$n$ & Clique sizes & $q$-degree & $a_{(n-1,1)}$ & $a_{(n-2,2)}$ & $a_{(n-2,1,1)}$ & $\Delta$\\
\midrule
5 & $(2,3,2)$ & 2 & 1 & 5 & 3 & 1\\
6 & $(2,3,3)$ & 2 & 2 & 6 & 3 & 1\\
7 & $(2,3,2,3)$ & 2 & 2 & 9 & 6 & 1\\
7 & $(2,3,3,2)$ & 2 & 2 & 10 & 6 & 2\\
7 & $(2,3,4)$ & 2 & 2 & 6 & 3 & 1\\
7 & $(2,5,2)^*$ & 4 & 1 & 5 & 3 & 1\\
7 & $(3,3,3)$ & 2 & 3 & 7 & 3 & 1\\
8 & $(2,2,3,3,2)$ & 2 & 2 & 13 & 10 & 1\\
8 & $(2,2,5,2)$ & 4 & 1 & 6 & 4 & 1\\
8 & $(2,3,2,3,2)$ & 2 & 2 & 14 & 10 & 2\\
8 & $(2,3,2,4)$ & 2 & 2 & 9 & 6 & 1\\
8 & $(2,3,3,3)$ & 2 & 3 & 11 & 6 & 2\\
8 & $(2,3,4,2)^*$ & 2 & 2 & 9 & 6 & 1\\
8 & $(2,3,5)$ & 2 & 2 & 6 & 3 & 1\\
8 & $(2,5,3)$ & 4 & 1 & 6 & 4 & 1\\
8 & $(3,2,3,3)$ & 2 & 3 & 10 & 6 & 1\\
8 & $(3,3,4)$ & 2 & 3 & 7 & 3 & 1\\
\bottomrule
\end{tabular}
\caption{All graph--degree pairs in the bounded search that violate the three-shape inequality.}
\label{tab:finite-search}
\end{table}

This is a finite computational result, not a classification of ribbon-positive clique chains. Failure to appear in Table~\ref{tab:finite-search} means only that the particular inequality of Proposition~\ref{prop:hook-inequality} did not detect a violation; it does not imply ribbon positivity. The search includes the five-vertex example and the three-triangle graph $T_3$ from Theorem~\ref{thm:triangle-chain-family}.

\section{A second degree-eight separating certificate}

For completeness, we include the original symmetric three-clique example. Let $G_8=K_3\veeone K_4\veeone K_3$ have maximal cliques
\[
 C_1=\{1,2,3\},\qquad C_2=\{3,4,5,6\},\qquad C_3=\{6,7,8\}.
\]
Its area sequence is $(2,1,3,2,1,2,1)$. Exact coloring enumeration and Kostka conversion give
\begin{align}\label{eq:G8-expansion}
 [q^3]\LLT_{G_8}(X;q)={}&s_{(7,1)}+8s_{(6,2)}+9s_{(6,1,1)}+10s_{(5,3)}\notag\\
 &+8s_{(5,2,1)}+s_{(5,1,1,1)}+s_{(4,4)}.
\end{align}

Let
\begin{align*}
\A=\{&(6,2),(4,3,1),(4,2,2),(4,2,1,1),(4,1,1,1,1),\\
 &(3,3,2),(3,3,1,1),(3,2,2,1),(3,2,1,1,1),(3,1,1,1,1,1),\\
 &(2,2,2,2),(2,2,2,1,1),(2,2,1,1,1,1)\}.
\end{align*}
Define $\Phi:\Sym_8\to\ZZ$ by
\[
 \Phi(s_\lambda)=
 \begin{cases}
 1,&\lambda\in\A,\\
 -1,&\lambda=(5,3),\\
 0,&\text{otherwise}.
 \end{cases}
\]
Put $A_S=\sum_{\lambda\in\A}d_{\lambda,S}$. Then
\[
 \Phi(r_\alpha)=A_{S(\alpha)}-d_{(5,3),S(\alpha)}.
\]

\begin{lemma}\label{lem:Phi-nonnegative}
For every composition $\alpha\vDash8$, one has $\Phi(r_\alpha)\geq0$.
\end{lemma}

\begin{proof}
It is enough to check the descent sets for which $d_{(5,3),S}>0$. Table~\ref{tab:phi-certificate} lists all 25 such sets and shows $A_S-d_{(5,3),S}\geq0$. The entries in the second column sum to 28, which is $|\SYT(5,3)|$ by the hook-length formula, so the list is exhaustive.
\end{proof}

\small
\begin{longtable}{@{}c r r r@{}}
\caption{All descent sets with $d_{(5,3),S}>0$.}\label{tab:phi-certificate}\\
\toprule
$S$ & $d_{(5,3),S}$ & $A_S$ & $\Phi(r_{\alpha(S)})$\\
\midrule
\endfirsthead
\toprule
$S$ & $d_{(5,3),S}$ & $A_S$ & $\Phi(r_{\alpha(S)})$\\
\midrule
\endhead
$\{3\}$ & 1 & 1 & 0\\
$\{4\}$ & 1 & 1 & 0\\
$\{5\}$ & 1 & 1 & 0\\
$\{1,4\}$ & 1 & 2 & 1\\
$\{1,5\}$ & 1 & 2 & 1\\
$\{1,6\}$ & 1 & 1 & 0\\
$\{2,4\}$ & 1 & 3 & 2\\
$\{2,5\}$ & 2 & 5 & 3\\
$\{2,6\}$ & 2 & 3 & 1\\
$\{2,7\}$ & 1 & 1 & 0\\
$\{3,5\}$ & 1 & 5 & 4\\
$\{3,6\}$ & 2 & 5 & 3\\
$\{3,7\}$ & 1 & 2 & 1\\
$\{4,6\}$ & 1 & 3 & 2\\
$\{4,7\}$ & 1 & 2 & 1\\
$\{1,3,5\}$ & 1 & 9 & 8\\
$\{1,3,6\}$ & 1 & 10 & 9\\
$\{1,3,7\}$ & 1 & 3 & 2\\
$\{1,4,6\}$ & 1 & 11 & 10\\
$\{1,4,7\}$ & 1 & 6 & 5\\
$\{1,5,7\}$ & 1 & 3 & 2\\
$\{2,4,6\}$ & 1 & 19 & 18\\
$\{2,4,7\}$ & 1 & 11 & 10\\
$\{2,5,7\}$ & 1 & 10 & 9\\
$\{3,5,7\}$ & 1 & 9 & 8\\
\bottomrule
\end{longtable}
\normalsize

\begin{theorem}\label{thm:G8}
There are no polynomials $b_\alpha(q)\in\ZZ_{\geq0}[q]$ such that
\[
 \LLT_{G_8}(X;q)=\sum_{\alpha\vDash8}b_\alpha(q)r_\alpha(X).
\]
\end{theorem}

\begin{proof}
The coefficient of $q^3$ in a putative expansion would be a nonnegative linear combination of ribbons. Lemma~\ref{lem:Phi-nonnegative} would force its $\Phi$-value to be nonnegative. But~\eqref{eq:G8-expansion} gives
\[
 \Phi([q^3]\LLT_{G_8})=8-10=-2,
\]
a contradiction.
\end{proof}

\section{Relation to existing ribbon-positive families and discussion}

Huh, Nam, and Yoo derive Schur expansions for unicellular LLT polynomials associated with complete graphs, paths, lollipop graphs, and melting lollipop graphs~\cite{HuhNamYoo2020}. Wang proves nonnegative ribbon--Schur expansions for the larger two-headed melting-lollipop family, whose graphs are defined as
\[
 (K_{m_1}^{(k_1)})^r+P_{n+2}+K_{m_2}^{(k_2)}
\]
with the parameters specified in~\cite[Definition~4.1]{Wang2025}. The two-triangle graph $T_2$ is Wang's Example~4.5. The infinite-family theorem begins at $T_3$; the first failing case is also included in our finite isomorphism check against Wang's family. The finite search checks all 17 graph--degree obstructions in Table~\ref{tab:finite-search}, up to abstract graph isomorphism, against all admissible two-headed melting-lollipop parameters at the corresponding vertex counts. None of those 17 underlying graphs is in Wang's family.

The results give three complementary forms of evidence that ribbon--Schur positivity is too restrictive to hold for all clique-chain LLT polynomials: an infinite family detected by a uniform Schur-coefficient inequality, a bounded search producing further small examples, and individual separating functionals for examples not detected by that inequality. They do not contradict the known Schur positivity of unicellular LLT polynomials and do not rule out other positive bases or direct tableau models for their Schur coefficients.

The three-shape inequality is only one necessary condition for membership in the ribbon-positive cone. A natural next question is whether other coefficientwise inequalities between standard-tableau descent distributions can produce additional facets or supporting half-spaces for this cone. Even a collection of such inequalities would not by itself characterize the cone, but it could provide a systematic method for finding further obstructions.

\section*{Reproducibility and computational method}

The ancillary directory contains a master verification script and four component programs, all using only the Python standard library. The file \texttt{verify\_all\_results.py} is a master script that runs the checks below. The original-obstruction verifier reproduces the four examples from the first version of this note, including both descent-set certificates. The triangle-chain verifier checks the five-vertex Schur expansion and directly enumerates the three relevant coloring statistics for $T_r$ for $2\leq r\leq12$, verifying the formulas in Theorem~\ref{thm:triangle-chain-family}. The additional-example verifier checks full Schur expansions for selected further clique chains. Finally, the bounded-search program enumerates all 59 clique chains with four through eight vertices and tests every $q$-degree against Proposition~\ref{prop:hook-inequality}; it verifies the 17 rows of Table~\ref{tab:finite-search} and checks Schur nonnegativity of the computed coefficients.

Run the complete verification from the source-package root with
\[
 \texttt{python3 anc/verify\_all\_results.py}.
\]
All calculations use exact integer arithmetic. The bounded search is exhaustive only within its stated graph and vertex ranges; it is not a proof that no additional clique-chain obstructions exist outside those ranges.

\section*{Use of AI tools}
OpenAI ChatGPT was used to assist with exploratory mathematical computation, development, and debugging of the exact verification program. The author is responsible for the mathematical claims, computations, and citations.

\end{document}